\documentclass[11pt]{article}

\usepackage{graphicx}
\usepackage{latexsym,amssymb}
\usepackage{amsthm}
\usepackage{indentfirst}
\usepackage{amsmath,mathtools}
\usepackage{color}
\usepackage{xcolor}
\usepackage{fourier}
\usepackage[colorlinks=true,urlcolor=blue,backref=page]{hyperref}
\usepackage{xurl}
\usepackage[all]{xy}
\usepackage{tikz}
\usetikzlibrary{arrows.meta}

\usepackage[a4paper,text={160true mm,230true mm},centering,top=35true mm,head=5true mm,headsep=2.5true mm,foot=8.5true mm]{geometry}

\newtheorem{theoremalph}{Theorem}

\newtheorem*{Main Theorem}{Main Theorem}

\newtheorem{Theorem}{Theorem}[section]
\newtheorem*{Theorem A}{Theorem A}
\newtheorem*{Theorem A'}{Theorem A'}
\newtheorem*{Theorem B'}{Theorem B'}

\newtheorem{Proposition}[Theorem]{Proposition}
\newtheorem{Lemma}[Theorem]{Lemma}

\newtheorem{Remark-numbered}[Theorem]{Remark}
\newtheorem{Corollary}[Theorem]{Corollary}

\newtheorem*{Claim}{Claim}
\newtheorem{Claim-numbered}[Theorem]{Claim}

\numberwithin{equation}{section}

  \def\CC{{\mathbb C}}

   \def\cP{{\cal P}} 
    
\def\cF{{\cal F}}

\newcommand{\id}{\operatorname{Id}}

\newcommand{\diff}{{\operatorname{Diff}}}

\def\diff{\operatorname{Diff}}

\def\dim{\operatorname{dim}}

\def\Per{\operatorname{Per}}

\newcommand{\R}{\mathbb R}

\newcommand{\htop}{h_{\mathrm{top}}}

\hypersetup{pdftitle={Growth Rate of \unichar{967}-Hyperbolic Periodic Points of C\textinfty{} Maps in Arbitrary Dimensions}}

\begin{document}

\title{Growth rate of $\chi$-hyperbolic periodic points of $C^\infty$ maps in arbitrary dimensions}

\author{Chiyi Luo, Xiao Ma and Dawei Yang\textsuperscript{*}}

\date{}
\makeatletter
\renewcommand{\@maketitle}{%
  \vspace*{-5.5mm}%
  \centering
  {\linespread{1}\LARGE \@title\par}%
  \vspace{.7em}%
  {\large \@author\par}%
  \vspace{-.45em}%
}
\makeatother
\maketitle

\begingroup
\renewcommand{\thefootnote}{}
\makeatletter
\renewcommand{\@makefntext}[1]{\noindent#1}
\makeatother
\footnotetext[0]{%
  \rule{0pt}{.95\baselineskip}\textsuperscript{*}\,Corresponding author.\par
  \noindent\makebox[5.5em][l]{\textit{MSC2020.}}Primary:~37C35.\quad Secondary:~37C25, 37B40.\par
  \noindent\makebox[5.5em][l]{\textit{Keywords.}}Hyperbolic periodic points, topological entropy,
  Lyapunov exponents, Yomdin--Gromov reparametrization.\par
  \nobreak\vskip .4\baselineskip
  \hrule width .4\columnwidth height .4pt
  \nobreak\vskip .4\baselineskip
  \noindent\hspace*{1.8em}This work was partially supported by the National Key R\&D Program of China (2022YFA1005801, 2024YFA1013602),\\
  the National Natural Science Foundation of China (12501244, 12622113, 12471188, 12325106, 12526207),\\
  the Early-Career Young Scientists and Technologists Project of Jiangxi Province (20252BEJ730033),\\
  and the Fundamental Research Funds for the Central Universities (WK0012026013).}
\endgroup

\begin{abstract}
For every $C^\infty$ map $f$ of a compact $m$-dimensional Riemannian manifold and every $\chi>0$, we show that the upper exponential growth rate of the number of $\chi$-hyperbolic periodic points is bounded above by the topological entropy $\htop(f)$.
The proof combines the classical Yomdin--Gromov reparametrization lemma with a simple criterion for the uniqueness of zeros.
\end{abstract}


\section{Introduction}\label{sec:introduction}
In smooth dynamical systems, the exponential growth rate of the number of periodic points is one of the most fundamental invariants measuring the complexity of orbits.
Artin and Mazur \cite{ArtinMazur1965} showed that, for a dense set of $C^r$ maps $f$ of a compact manifold, the number of isolated fixed points of $f^n$ grows at most exponentially with $n$.
Around the same time, Smale \cite{Smale1965} showed through his horseshoe construction that exponential growth of periodic points can persist under perturbations.
He subsequently asked whether the dynamical zeta function is generically rational \cite[Problem~4.5]{Smale1967}.
A closely related question is whether the Artin--Mazur exponential upper bound holds generically.

In general, the above two questions have negative answers.
For $2\leq r<\infty$, Kaloshin \cite{Kaloshin2000} proved that, in Newhouse domains of $\diff^r(M)$ with $\dim M\geq2$, generic diffeomorphisms exhibit arbitrarily fast growth of the number of periodic points.
In the $C^1$ topology, Bonatti--D\'iaz--Fisher \cite{BonattiDiazFisher2008} showed that, for generic diffeomorphisms, the number of periodic points in every homoclinic class containing hyperbolic saddles of different indices grows superexponentially.
Such homoclinic classes occur for generic diffeomorphisms in certain nonempty open subsets of $\diff^1(M)$ when $\dim M\geq3$.
For \(C^\infty\) diffeomorphisms, arbitrarily fast growth of the number of periodic points is generic in certain nonempty open subsets of \(\operatorname{Diff}^\infty(M)\). This follows from the work of Turaev \cite{Turaev2015} in dimension two and was established by Berger \cite{Berger2021} in dimensions three and higher.
By the Kupka--Smale theorem \cite[Theorem 6.7(a)]{Smale1967}, we may further assume that all periodic points are hyperbolic.

However, in the uniformly hyperbolic setting, where all periodic points are hyperbolic with Lyapunov exponents uniformly bounded away from zero, superexponential growth is impossible.
Indeed, Bowen \cite{Bowen1971} proved that for Axiom~A diffeomorphisms, the exponential growth rate of periodic points coincides with the topological entropy.
These results naturally raise the following question beyond the uniformly hyperbolic setting: if one restricts attention to periodic points whose Lyapunov exponents are uniformly bounded away from zero, is their exponential growth rate finite, and what is the optimal upper bound?

For surface diffeomorphisms, this question was addressed by Katok and Burguet.
Katok's horseshoe approximation theorem \cite{Katok1980} implies that, for every $C^{1+\alpha}$ surface diffeomorphism $f$ with positive topological entropy, the exponential growth rate of $\chi$-hyperbolic saddle periodic points is bounded below by $\htop(f)$ whenever $0<\chi<\htop(f)$.
The corresponding upper bound was established by Burguet \cite{Burguet}, who obtained a quantitative estimate for $C^r$ surface diffeomorphisms with $r>1$.
In particular, for $C^\infty$ surface diffeomorphisms, the exponential growth rate of such $\chi$-hyperbolic saddle periodic points coincides with $\htop(f)$.

In this paper, we study the exponential growth rate of the number of hyperbolic periodic points whose Lyapunov exponents are uniformly bounded away from zero.
We establish a quantitative upper bound for this growth rate for $C^r$ maps of compact Riemannian manifolds of arbitrary dimension, where $r\geq 2$ is an integer.
In particular, for $C^\infty$ maps, this growth rate is bounded above by the topological entropy.
We impose no invertibility assumption on the maps; in particular, critical points are allowed.
Moreover, the hyperbolic periodic points under consideration need not be of saddle type.

We now state the main results of this paper.
Let $M$ be a compact smooth Riemannian manifold of dimension $m\geq1$, and let $f:M\to M$ be a $C^1$ map.
For each periodic point $x\in M$ of least period $p\geq1$, denote by $\mu_1(x),\ldots,\mu_m(x)$ the (complex) eigenvalues of $Df^p(x)$, counted with multiplicity.
The Lyapunov exponents of $f$ at $x$ are given by
$$
\lambda_i(x):=\frac{1}{p}\log|\mu_i(x)|,
\qquad 1\leq i\leq m,
$$
with the convention $\log 0:=-\infty$ (so that $\lambda_i(x)\in[-\infty,+\infty)$).
For $\chi>0$, a periodic point $x$ is said to be \emph{$\chi$-hyperbolic} if $|\lambda_i(x)|>\chi$ for every $1\leq i\leq m$ (equivalently, $|\mu_i(x)|<e^{-\chi p}$ or $|\mu_i(x)|>e^{\chi p}$ for every $1\leq i\leq m$).
For each integer $N\geq1$, we denote by
\begin{equation}\label{eq:hyperbolic-periodic-points}
	\Per_N^\chi(f):=
	\big\{x\in M:x\text{ is a $\chi$-hyperbolic periodic point of least period at most }N\big\}.
\end{equation}
Our first main result is stated as follows.
\begin{theoremalph}\label{thm:smooth-growth-bound}
	Let $M$ be a compact smooth Riemannian manifold of dimension $m\geq1$, and let $f:M\to M$ be a $C^\infty$ map.
	For every $\chi>0$, the set $\Per_N^\chi(f)$ is finite for every integer $N\geq1$, and
	\begin{equation}\label{eq:smooth-growth-bound}
		\limsup_{N\to\infty}\frac{1}{N}\log \#\Per_N^\chi(f) \leq\htop(f).
	\end{equation}
\end{theoremalph}
Equality does not hold in general, as can be seen, for example, by considering the product of an Anosov diffeomorphism and an irrational rotation.
Under the assumptions of Theorem~\ref{thm:smooth-growth-bound}, suppose in addition that $f$ is a diffeomorphism and that there exist $\lambda>0$ and a sequence of hyperbolic ergodic measures $(\mu_k)_{k\geq1}$ whose Lyapunov exponents all lie outside $[-\lambda,\lambda]$ and such that $h_{\mu_k}(f)\to\htop(f)$ as $k\to\infty$.
Then, by the refined version of Katok's lower bound \cite{Katok1980} given in \cite[Theorem~3.3]{ACW2021}, the upper limit in \eqref{eq:smooth-growth-bound} can be replaced by a limit, and equality holds for every $0<\chi<\min\{\lambda,\htop(f)\}$.

Let $f:M\to M$ be a $C^r$ map with an integer $r\geq2$, and define
\begin{equation}\label{eq:derivative-growth-rate}
	R(f):=\lim_{n\to\infty}\frac{1}{n}\log^+\|Df^n\|_\infty,
\end{equation}
where $\log^+ t:=\max\{0,~\log t\}$, $\|Df^n\|_\infty:=\sup_{x\in M}\|Df^n(x)\|$, and the operator norm is induced by a smooth Riemannian metric on $M$.
By subadditivity and the compactness of $M$, this limit exists and is independent of the choice of Riemannian metric.
Theorem~\ref{thm:smooth-growth-bound} is a direct consequence of the following quantitative upper bound for $C^r$ maps.

\begin{theoremalph}\label{thm:finite-regularity-growth-bound}
Let $M$ be a compact smooth Riemannian manifold of dimension $m\geq1$, and let $f:M\to M$ be a $C^r$ map with an integer $r\geq2$.
For every $\chi>0$, the set $\Per_N^\chi(f)$ is finite for every integer $N\geq1$, and
\begin{equation}\label{eq:finite-regularity-growth-bound}
	\limsup_{N\to\infty}\frac{1}{N}\log\#\Per_N^\chi(f)
	\leq\htop(f)+\frac{m(2m+1)}{r}R(f).
\end{equation}
\end{theoremalph}

Since every $C^\infty$ map is of class $C^r$ for every integer $r\geq2$, letting $r\to\infty$ in \eqref{eq:finite-regularity-growth-bound} immediately yields Theorem~\ref{thm:smooth-growth-bound}.
In Section~\ref{sec:periodic-expansiveness}, we also derive several consequences of our local estimate for $C^\infty$ maps, including asymptotic periodic expansiveness (answering \cite[Question~3.1]{Burguet} in arbitrary dimensions).

We now outline the main ideas of the proof.
In local coordinates, periodic points can be viewed as zeros of the map $f^n-\id$.
Thus, the problem of counting periodic points can be reduced to that of counting zeros of a suitable map.
We begin with a simple observation concerning functions defined on $[0,1]$ (here $\|g\|_\infty:=\sup_{t\in[0,1]}|g(t)|$):

\smallskip

\noindent \textit{Fact:  Fix $M>0$ and $\eta>0$. There exists $\varepsilon=\varepsilon(M,\eta)>0$ such that, for every compact interval $I\subset\R$, any $C^2$ function $f:I\to\R$ satisfying $\|f''\|_\infty\leq M$ and $\|f\|_\infty\leq\varepsilon$ has at most one zero $x\in I$ with $|f'(x)|\geq\eta$.} 

\begin{figure}[htbp] \label{Fig:1}
	\centering
	\begin{tikzpicture}[scale=1.0, >=Stealth, font=\small]
		\fill[gray!13] (0.8,-0.85) rectangle (9.2,0.85);
		
		\draw[dashed, gray!75, line width=0.6pt] (0.8,0.85) -- (9.2,0.85)
		node[right, black] {$+\varepsilon$};
		\draw[dashed, gray!75, line width=0.6pt] (0.8,-0.85) -- (9.2,-0.85)
		node[right, black] {$-\varepsilon$};
		
		\draw[dotted, gray!55, line width=0.5pt] (0.8,-1.1) -- (0.8,2.85);
		\draw[dotted, gray!55, line width=0.5pt] (9.2,-1.1) -- (9.2,2.85);
		
		\draw[->, line width=0.7pt] (-0.25,0) -- (9.85,0) node[right] {$t$};
		\draw[->, line width=0.7pt] (0.1,-1.2) -- (0.1,2.95);
		
		\draw (0.8,0.07) -- (0.8,-0.07);
		\node[above left, xshift=1pt, yshift=1pt] at (0.8,0) {$a$};
		\draw (9.2,0.07) -- (9.2,-0.07);
		\node[above right, xshift=-2pt, yshift=1pt] at (9.2,0) {$b$};
		
		\draw[blue!70!black, dashed, line width=1.0pt, domain=1.8:6.6, samples=80]
		plot (\x, {2.0*(1 - ((\x - 4.2)/2.4)^2)});
		
		\draw[black, line width=1.15pt]
		(0.8,-0.58)
		.. controls (1.2,-0.54) and (1.48,-0.42) .. (1.8,0)
		.. controls (2.45,1.30) and (3.2,2.45) .. (4.2,2.45)
		.. controls (5.4,2.45) and (6.65,1.15) .. (7.6,0)
		.. controls (8.1,-0.52) and (8.65,-0.60) .. (9.2,-0.42);
		
		\node[black, above left] at (3.02,2.10) {$f(t)$};
		
		\node[blue!70!black, right] (parablabel) at (6.9,1.72)
		{$\eta(t-x)-\frac{M}{2}(t-x)^2$};
		\draw[blue!70!black, ->, line width=0.55pt, shorten >=2pt,
		preaction={draw=white, line width=2.4pt}]
		(parablabel.west) to[out=190, in=35] (5.75,1.16);
		
		\draw[dotted, red!75!black, line width=0.85pt] (4.2,0) -- (4.2,2.45);
		
		\draw[dotted, blue!65!black, line width=0.65pt] (0.1,2.0) -- (4.2,2.0);
		\node[left, blue!70!black] at (0.1,2.0) {$\frac{\eta^2}{2M}$};
		
		\fill[black] (1.8,0) circle (1.8pt);
		\node[below right, xshift=-1pt, yshift=-2pt] at (1.8,0) {$x$};
		
		\fill[red!75!black] (4.2,0) circle (1.7pt);
		\node[below, red!75!black, yshift=-3pt] at (4.2,0) {$z = x+\frac{\eta}{M}$};
		
		\fill[blue!70!black] (6.6,0) circle (1.6pt);
		\node[below, blue!70!black, yshift=-3pt] at (6.55,0) {$x+\frac{2\eta}{M}$};
		
		\fill[black] (7.6,0) circle (1.8pt);
		\node[above right, xshift=-1pt, yshift=2pt] at (7.6,0) {$y$};
		
		\fill[blue!70!black] (4.2,2.0) circle (1.7pt);
		\fill[red!75!black] (4.2,2.45) circle (2.0pt);
		\node[red!75!black, above right, xshift=2pt, yshift=0pt]
		at (4.2,2.45) {$f(z)\ge\frac{\eta^2}{2M}>\varepsilon$};
		
		\node[gray!65!black, font=\footnotesize] at (8.55,0.48) {$|f|\le\varepsilon$};
	\end{tikzpicture}
	\caption{Black: graph of $f(t)$ on $I=[a,b]$; blue: graph of $q(t)=\eta(t-x)-\frac{M}{2}(t-x)^2$.}
	\label{fig:zero-uniqueness-1d}
\end{figure}
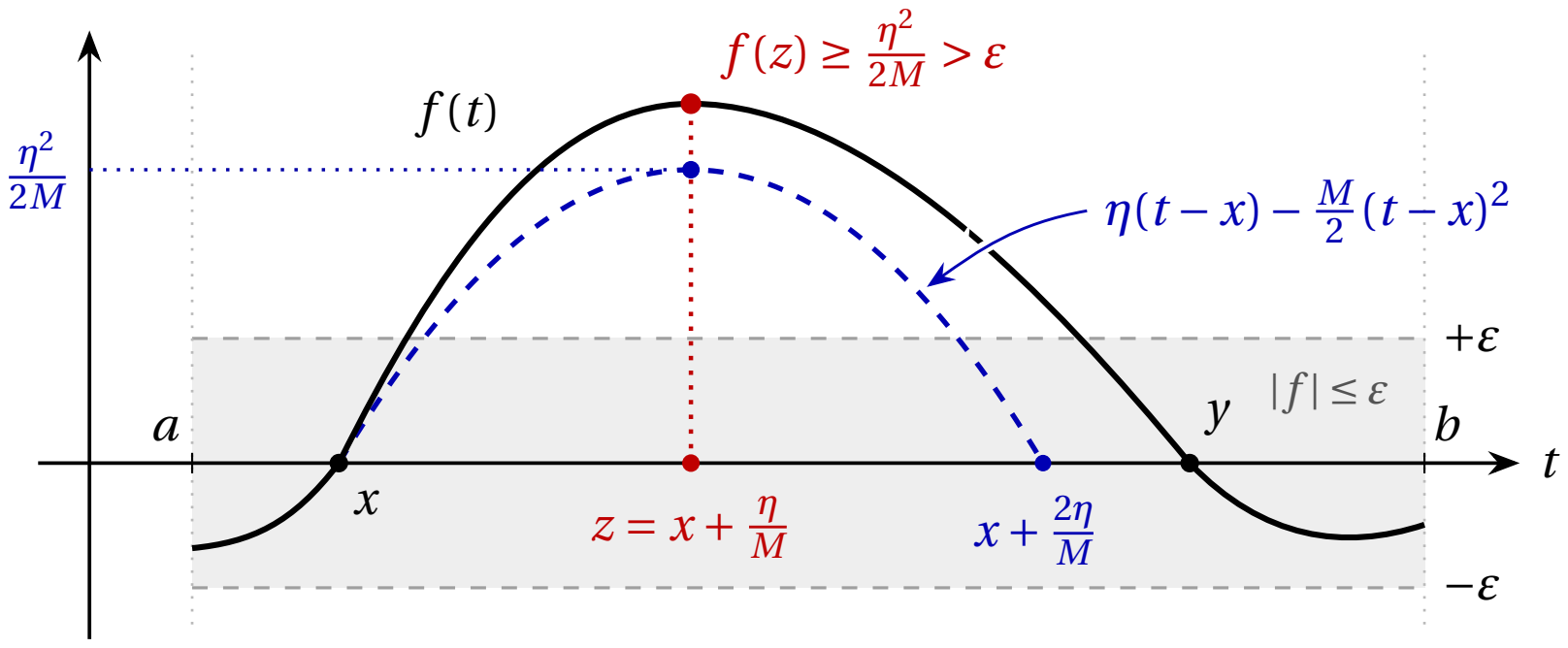
		
The proof is straightforward (see Figure~\ref{Fig:1}).
Suppose that $x\in I$ satisfies $f(x)=0$ and $f'(x)\geq\eta$.
By $f''\geq-M$ on $I$, $f(t)\geq\eta(t-x)-(M/2)(t-x)^2$ for every $t\in[x,b]$.
Thus, to the right of $x$, the graph of $f$ lies on or above the blue parabola.
If $f$ had another zero $y\in(x,b]$, then there must exist a point $z$ such that $f(z)>\varepsilon$, contradicting $\|f\|_\infty\leq\varepsilon$, provided that $\varepsilon<\eta^2/(2M)$.
The remaining cases, where $y<x$ or $f'(x)\leq-\eta$, are treated analogously.

This observation extends naturally to higher dimensions.
The interval $I\subset\R$ can be replaced by an arbitrary connected subset $S\subset\R^m$, and the function $f$ by a $C^1$ map $F:U\to\R^m$ defined on an open neighborhood $U$ of $S$.
Accordingly, the lower bound on $|f'(x)|$ is replaced by a lower bound on $|\det DF(x)|$.
This condition is precisely what $\chi$-hyperbolic periodic points satisfy:
\begin{itemize}
 \item	there exists a constant $\eta=\eta(\chi,m)>0$ such that $|\det(Df^n(x)-\id_{T_xM})|>\eta$ for every $n\geq 1$ and every $\chi$-hyperbolic periodic point $x$ with $f^n(x)=x$.
\end{itemize}
It remains to control $\sup_{x\in S}\|F(x)\|$ and the first derivative of $F$ on $S$, and to establish a uniform two-point Taylor estimate on $S$.
Under these conditions, we show that $S$ contains at most one such zero; see Lemma~\ref{lem:zero-uniqueness-on-connected-sets}.

To control the derivatives of $F$ after reparametrization, we use the classical Yomdin--Gromov local reparametrization lemma \cite{Yomdin1987Volume,Yomdin1987Resolution,Gromov1987,Burguet2008}.
By a further application of this lemma, we cover the zeros under consideration by finitely many connected sets on which $\|F\|$ is sufficiently small.
By the above observation, each of these sets contains at most one such zero.
In this way, the problem of counting periodic points is reduced to that of counting reparametrizations, for which the Yomdin--Gromov theory provides quantitative bounds.

Finally, we describe the organization of the paper.
In Section~\ref{sec:local-reparametrization}, we establish a local reparametrization lemma for Bowen balls and show that the resulting reparametrizations satisfy the hypotheses of the zero-counting theorem.
In Section~\ref{sec:zero-counting}, we prove the key zero-counting theorem (Theorem~\ref{thm:zero-counting}).
In Section~\ref{sec:periodic-point-counting}, we combine the local reparametrization lemma with the zero-counting theorem to establish an upper bound on the number of $\chi$-hyperbolic periodic points in Bowen balls.
Finally, in Section~\ref{sec:periodic-expansiveness}, we present applications to periodic entropy expansiveness, measures of maximal entropy, and topological pressure.

\section{Local reparametrization lemmas}\label{sec:local-reparametrization}
The classical Yomdin--Gromov reparametrization lemma \cite{Yomdin1987Volume,Yomdin1987Resolution,Gromov1987,Burguet2008} allows us to control the derivatives of smooth maps after reparametrization and provides quantitative bounds on the number of reparametrizations.
In this section, we use this result to establish a local reparametrization lemma for Bowen balls and derive a corollary which we shall use to estimate the number of $\chi$-hyperbolic periodic points.

We call a $C^1$ map $\theta:(0,1)^m\to(0,1)^m$ a
\emph{reparametrization}.
For simplicity, whenever a map $\psi:(0,1)^m\to\mathbb R^s$
admits a continuous extension to $[0,1]^m$, we use the same
symbol $\psi$ to denote its extension. Note that any
reparametrization $\theta$ satisfying $\|D\theta\|_\infty\leq 1$
is $1$-Lipschitz and hence admits a unique continuous extension
to $[0,1]^m$.

\subsection{One-step local reparametrization lemma}\label{subsec:one-step-reparametrization}

Let $U$ and $V$ be open subsets of finite-dimensional Euclidean spaces, and let $h:U\to V$ be a $C^k$ map.
For each integer $1\leq s\leq k$, we denote by $\|D^s h(x)\|$ the operator norm of the multilinear map $D^s h(x)$, and adopt the convention that $\|D^0 h(x)\|=\|h(x)\|$.
We set
$$
\|D^s h\|_\infty:=\sup_{x\in U}\|D^s h(x)\|,
\qquad
\|h\|_{C^k}:=\max_{0\leq s\leq k}\|D^s h\|_\infty.
$$
We first recall a local reparametrization lemma for polynomial maps. 
Its proof follows from \cite[Corollary~6]{Burguet2008}.

\begin{Lemma}\label{lem:polynomial-reparametrization}
For every pair of integers $m\geq1$ and $r\geq2$, there exists a constant $K=K(m,r)\geq1$ with the following property.
Let $P:\R^m\to\R^m$ be a polynomial map of degree at most $r$, and set
$$
U:=\big\{t\in(0,1)^m:\|P(t)\|<5/4\big\}.
$$
Then there exists a finite family $\Theta$ of analytic reparametrizations $\theta:(0,1)^m\to(0,1)^m$, each extending continuously to $[0,1]^m$, such that
\begin{enumerate}
	\item[(1)] $\overline{U}=\bigcup_{\theta\in\Theta}\theta([0,1]^m)$ and $\#\Theta\leq K$;
	\item[(2)] $\|D^s\theta\|_\infty\leq1$ and $\|D^s(P\circ\theta)\|_\infty\leq1$ for every $1\leq s\leq r$ and every $\theta\in\Theta$.
\end{enumerate}
\end{Lemma}

We now turn to the reparametrization lemma for general $C^r$ maps, which is stated as follows.

\begin{Lemma}\label{lem:one-step-reparametrization}
	For every pair of integers $m\geq1$ and $r\geq2$, there exists a constant $C_1=C_1(m,r)\geq1$ with the following property.
	Let $g:(0,1)^m\to\R^m$ be a $C^r$ map extending continuously to $[0,1]^m$ with $\|D^r g\|_\infty<\infty$.
	Then, there exists a finite family $\Theta$ of analytic reparametrizations $\theta:(0,1)^m\to(0,1)^m$, each extending continuously to $[0,1]^m$, such that
	\begin{enumerate}
		\item[(1)] $\big\{t\in[0,1]^m:\|g(t)\|\leq1\big\}\subset\bigcup_{\theta\in\Theta}\theta([0,1]^m)\subset \big\{t\in[0,1]^m:\|g(t)\|\leq3/2 \big\}$;
		\item[(2)] $\#\Theta\leq C_1\cdot \max \big\{1,~\|D^r g\|_\infty \big\}^{m/r}$;
		\item[(3)] $\|D^s\theta\|_\infty\leq1$ and $\|D^s(g\circ\theta)\|_\infty\leq1$ for every $1\leq s\leq r$ and every $\theta\in\Theta$.
	\end{enumerate}
\end{Lemma}

\begin{proof}
The bounds on the number of reparametrizations and their derivatives up to order $r$ are classical consequences of Yomdin's reparametrization lemma \cite{Yomdin1987Volume,Yomdin1987Resolution,Gromov1987,Burguet2008}.
For completeness, we give a detailed proof below.

Fix an integer $k\geq1$, to be chosen later.
We divide $[0,1]^m$ into $k^m$ closed subcubes of side length $1/k$ with pairwise disjoint interiors.
Let $\mathcal A$ be the family of affine maps of the form $\tau(x)=k^{-1}x+b$ mapping $[0,1]^m$ onto these subcubes.
In particular, $\#\mathcal A=k^m$.
For every $\tau\in\mathcal A$, we have
\[
\|D^r(g\circ\tau)\|_\infty \le k^{-r}\|D^r g\|_\infty < \frac{1}{8m^r},~~~~\Big(\text{by setting}~~k:=\bigl\lfloor m\,(8\|D^r g\|_\infty)^{1/r}\bigr\rfloor+1\Big).
\]
Let $P_\tau$ be the Taylor polynomial of degree $r-1$ of $g\circ\tau$ at the center of $(0,1)^m$.
By Taylor's theorem,
$$
\|g\circ\tau-P_\tau\|_{C^r}
\leq m^r\|D^r(g\circ\tau)\|_\infty
\leq\frac{1}{8}.
$$
Since $g$ extends continuously to $[0,1]^m$, it follows that $\|g(\tau(t))-P_\tau(t)\|\leq1/8$ for every $t\in[0,1]^m$.

For each $\tau\in\mathcal A$, define $U_\tau:=\big\{t\in(0,1)^m:\|P_\tau(t)\|<5/4\big\}$.
If $t\in[0,1]^m$ satisfies $\|g(\tau(t))\|\leq1$, then $\|P_\tau(t)\|\leq1+1/8<5/4$, and hence $t\in\overline{U_\tau}$.
By Lemma~\ref{lem:polynomial-reparametrization}, there exists a constant $K=K(m,r)\geq1$ such that, for every $\tau\in\mathcal A$, there is a finite family $\Theta_\tau$ of analytic reparametrizations $\varphi:(0,1)^m\to(0,1)^m$, each extending continuously to $[0,1]^m$, satisfying
\begin{enumerate}
	\item [(a)] $\overline{U_\tau}=\bigcup_{\varphi\in\Theta_\tau}\varphi([0,1]^m)$ and $\#\Theta_\tau\leq K$;
	\item [(b)] $\|D^s\varphi\|_\infty\leq1$ and $\|D^s(P_\tau\circ\varphi)\|_\infty \leq 1$ for every $\varphi\in\Theta_\tau$ and every $1\leq s\leq r$.
\end{enumerate}
For every $\varphi\in\Theta_\tau$, since $\varphi([0,1]^m)\subset\overline{U_\tau}$, we have $\|P_\tau\circ\varphi(t)\|\leq5/4$ for every $t\in[0,1]^m$.
Consequently,
$$\|g\circ\tau\circ\varphi(t)\|\leq\|P_\tau\circ\varphi(t)\|+\|(g\circ\tau-P_\tau)\circ\varphi(t)\|\leq\frac54+\frac18<\frac32,~~\forall t\in [0,1]^m.$$
Moreover, writing
$g\circ\tau\circ\varphi=P_\tau\circ\varphi+(g\circ\tau-P_\tau)\circ\varphi$,
and using the Fa\`a di Bruno formula together with the estimates
$\|D^s\varphi\|_\infty\leq1$, $\|D^s(P_\tau\circ\varphi)\|_\infty\leq1$,
and $\|g\circ\tau-P_\tau\|_{C^r}\leq1/8$, there exists an integer $K_1=K_1(m,r)\geq1$ depending only on $m$ and $r$ such that
$$
\|D^s(g\circ\tau\circ\varphi)\|_\infty\leq K_1,~~~~\forall 1\leq s\leq r.
$$

Finally, we divide $[0,1]^m$ into $K_1^m$ closed subcubes of side length $1/K_1$ with pairwise disjoint interiors.
Let $\mathcal B$ be the family of affine maps of the form $\nu(t)=K_1^{-1}t+b$ mapping $[0,1]^m$ onto these subcubes.
In particular, $\#\mathcal B=K_1^m$.
Set 
$$\Theta:=\big\{\tau\circ\varphi\circ\nu:\tau\in\mathcal A,\ \varphi\in\Theta_\tau,\ \nu\in\mathcal B\big\}.$$
By construction, every $\theta\in\Theta$ is an analytic reparametrization from $(0,1)^m$ into $(0,1)^m$ and extends continuously to $[0,1]^m$.
We now verify properties {\rm (1)--(3)}.
Property~(1) follows directly from the construction of $\Theta$.
To verify {\rm (2)}, recall that $k=\bigl\lfloor m(8\|D^r g\|_\infty)^{1/r}\bigr\rfloor+1$.
It follows that
$$\#\Theta\leq(\#\mathcal A)K(\#\mathcal B)=k^mK(m,r)K_1(m,r)^m\leq C_1(m,r)\max\{1,\|D^r g\|_\infty\}^{m/r},$$
where $C_1(m,r)\geq 1$ is a constant depending only on $m$ and $r$.
Finally, for every $\theta=\tau\circ\varphi\circ\nu\in\Theta$ and every $1\leq s\leq r$, we have
$$
\|D^s\theta\|_\infty\leq k^{-1}K_1^{-s}\cdot \|D^s\varphi\|_\infty\le 1,~~~~
\|D^s(g\circ\theta)\|_\infty\leq K_1^{-s}\cdot \|D^s(g\circ\tau\circ\varphi)\|_\infty
\le 1.
$$
This establishes (3) and completes the proof.
\end{proof}

\subsection{Local reparametrization lemma for lifted Bowen balls}\label{subsec:lifted-bowen-balls}
In this section, we prepare for the local reparametrization lemma for Bowen balls on manifolds by first working in an abstract setting.
Fix an integer $n\geq1$, and let $\mathcal{E}=\{(E_k,(\cdot,\cdot)_k)\}_{k=0}^{n}$ be a sequence of $m$-dimensional Euclidean inner product spaces.
For each $0\leq k\leq n$, let $\|\cdot\|_k$ denote the norm induced by $(\cdot,\cdot)_k$ on $E_k$.
Fix a constant $\Upsilon\geq1$ and consider a sequence of $C^r$ maps
$$
\mathcal{F}:=\big\{F_k:\{v\in E_k:\|v\|_k<2\}\to E_{k+1}\big\}_{k=0}^{n-1}
$$
satisfying $F_k(0_k)=0_{k+1}$ for every $0\leq k<n$ and $\|\mathcal{F}\|_{C^r}\leq\Upsilon$, where
$$
\|\mathcal{F}\|_{C^r}:=\max_{0\leq k<n}\|F_k\|_{C^r}=\max_{0\leq k<n}~\sup_{\|v\|_k<2}~\max_{0\leq s\leq r}~\|D^sF_k(v)\|.
$$
We write $F^j:=F_{j-1}\circ\cdots\circ F_0$ for $1\leq j\leq n$, with $F^0:=\mathrm{Id}|_{E_0}$, wherever these compositions are defined.
For each $\delta>0$, define
\begin{equation}\label{eq:lifted-bowen-ball}
	B_n(\delta,\mathcal{F}):=\big\{x\in E_0:\|F^i(x)\|_i\leq\delta,\ \forall\,0\leq i\leq n\big\}.
\end{equation}
In later applications, each $F_k$ will be a local lift of $f$ at a point of the manifold.
We now state the following local reparametrization lemma for lifted Bowen balls.

\begin{Lemma}\label{lem:bowen-ball-reparametrization}
Let $m\geq1$ and $r\geq2$ be two integers, and fix $\Upsilon\geq1$.
There exist constants $C=C(m,r)>1$ and $\delta_0=\delta_0(r,\Upsilon)\in(0,1/3)$ such that, for every
\begin{itemize}
	\item sequence $\mathcal E=\{E_k\}_{k=0}^n$ and sequence of maps $\mathcal F=\{F_k\}_{k=0}^{n-1}$ as above with $\|\mathcal F\|_{C^r}\leq\Upsilon$;
	\item $0<\delta\leq \delta_0$ and $C^r$ map $\sigma:[0,1]^m\to E_0$ with $\|\sigma\|_{C^r}\leq\delta$,
\end{itemize}
there exists a finite set $\Theta$ of analytic reparametrizations $\theta:(0,1)^m\to(0,1)^m$, each extending continuously to $[0,1]^m$, satisfying the following properties:
\begin{enumerate}
\item[(1)] $\bigcup_{\theta \in \Theta} \theta([0,1]^m)\supset \{t\in [0,1]^m: \sigma(t)\in B_n(\delta,\mathcal{F})\}$;
\item[(2)] $\|D^s\theta\|_{\infty}\leq 1$ for every $\theta\in \Theta$ and every $1\leq s \leq r$;
\item[(3)] for every $\theta \in \Theta$ and every $0\leq j\leq n$, $\|F^j \circ \sigma \circ \theta\|_{\infty}\leq 3\delta/2$ and $\max\limits_{1\leq s\leq r}\|D^s(F^j \circ \sigma \circ \theta)\|_{\infty}\leq \delta$;
\item[(4)] $\# \Theta \leq C(m,r)^n \cdot \prod_{i=0}^{n-1} \max \big\{1,~\|DF_i(0_i)\|^{\frac{m}{r}}\big\}$.
\end{enumerate}
\end{Lemma}

Before proving Lemma~\ref{lem:bowen-ball-reparametrization}, we recall the following consequence of the Fa\`a di Bruno formula.
For every integer $r\geq2$, there exists an integer $N(r)\geq3$ with the following property.
For every integer $m\geq1$, every open set $V\subset\R^m$, every finite-dimensional normed space $W$, and every $1\leq s\leq r$, if $v:(0,1)^m\to V$ and $u:V\to W$ are $C^r$ maps satisfying $\|D^j v\|_\infty\leq a\leq1$ for all $1\leq j\leq s$, then 
\begin{equation}\label{eq:composition-derivative-bound}
	\|D^s(u\circ v)\|_\infty
	\leq a\cdot \|(Du)\circ v\|_\infty
	+a^2(N(r)-2)\cdot \max_{2\leq k\leq s}\|(D^ku)\circ v\|_\infty,
\end{equation}
where the second term is understood to be zero when $s=1$.

\begin{proof}
For convenience, by choosing suitable linear isometries, we may identify each $(E_k,\|\cdot\|_k)$ with $\R^m$ equipped with the Euclidean norm $\|\cdot\|$.
Let $N:=N(r)\geq3$ be the integer in \eqref{eq:composition-derivative-bound}, and let $C_1:=C_1(m,r)\geq1$ be the constant given by Lemma~\ref{lem:one-step-reparametrization}.
We set
$$\delta_0:=(2N\Upsilon)^{-1} \in (0, 1/3),\quad C(m,r):=2^{m/r}C_1 N^m.$$
We proceed by induction on $n\geq0$.
For $n=0$, the singleton family $\Theta_0:=\{\id\}$ clearly satisfies {\rm (1)--(4)}.
Now let $n\geq1$ and suppose that $\Theta_{n-1}$ satisfies properties {\rm (1)--(4)} at step $n-1$.

Fix $\theta\in\Theta_{n-1}$ and set $h:=F^{n-1}\circ\sigma\circ\theta$.
By the inductive hypothesis~(3), we have $\|D^s h\|_\infty\leq\delta$ for every $1\leq s\leq r$.
Define $g:=\delta^{-1}(F_{n-1}\circ h)$, which is $C^r$ on $(0,1)^m$ and extends continuously to $[0,1]^m$.
Applying \eqref{eq:composition-derivative-bound} with $u=F_{n-1}$, $v=h$, and $a=\delta$, we obtain
\begin{align*}
	\|D^r g\|_\infty
	&\le \|(DF_{n-1})\circ h\|_\infty + \delta(N-2)\Upsilon \leq \|DF_{n-1}(0)\| + \|D^2 F_{n-1}\|_\infty\cdot \|h\|_\infty + \delta(N-2)\Upsilon\\
	&\le \|DF_{n-1}(0)\| + 2\delta\Upsilon + \delta(N-2)\Upsilon \leq \|DF_{n-1}(0)\| + N\Upsilon\delta \\
	&\leq \|DF_{n-1}(0)\| + \tfrac12 \le 2\max \big\{1,\|DF_{n-1}(0)\|\big\},
\end{align*}
where we have used $\|h\|_\infty\leq2\delta$, $\|D^2F_{n-1}\|_\infty\leq\Upsilon$, and $\delta\leq\delta_0=(2N\Upsilon)^{-1}$.
Applying Lemma~\ref{lem:one-step-reparametrization} to $g$, we obtain a finite family $\mathcal V_\theta$ of analytic reparametrizations $\eta:(0,1)^m\to(0,1)^m$.

We divide $[0,1]^m$ into $N^m$ closed subcubes of side length $1/N$ with pairwise disjoint interiors.
Let $\mathcal B$ be the family of affine maps of the form $\nu(t)=N^{-1}t+b'$ mapping $[0,1]^m$ onto these subcubes, and set
$$\Theta_n:=\bigl\{\theta\circ\eta\circ\nu:\theta\in\Theta_{n-1},\ \eta\in\mathcal V_\theta,\ \nu\in\mathcal B\bigr\}.$$
Since each $\nu\in\mathcal B$ is an affine contraction with ratio $N^{-1}$, by Lemma~\ref{lem:one-step-reparametrization}{\rm (3)}, we have
$$
\|D^s(\eta\circ\nu)\|_\infty \leq N^{-s}\|D^s\eta\|_\infty \leq N^{-1},~~\forall 1\leq s\leq r.
$$
We now verify properties {\rm (1)--(4)} for $\Theta_n$.
Property~{\rm (1)} follows directly from the inductive hypothesis~{\rm (1)} and Lemma~\ref{lem:one-step-reparametrization}{\rm (1)}.
To verify {\rm (2)}, applying \eqref{eq:composition-derivative-bound} to $u=\theta$ and $v=\eta\circ\nu$ with $a=N^{-1}$ yields
$$
\|D^s(\theta\circ\eta\circ\nu)\|_\infty
\leq N^{-1}+N^{-2}(N-2)<1
$$
for every $1\leq s\leq r$.
This establishes {\rm (2)}.
To verify {\rm (3)}, first consider $0\leq j\leq n-1$.
Since $\eta\circ\nu$ maps $[0,1]^m$ into itself, we have
$$
\|F^j\circ\sigma\circ\theta\circ\eta\circ\nu\|_\infty
\leq\|F^j\circ\sigma\circ\theta\|_\infty
\leq3\delta/2.
$$
Applying \eqref{eq:composition-derivative-bound} to $u=F^j\circ\sigma\circ\theta$ and $v=\eta\circ\nu$ with $a=N^{-1}$, we obtain
$$
\|D^s(F^j\circ\sigma\circ\theta\circ\eta\circ\nu)\|_\infty
\leq N^{-1}\delta+N^{-2}(N-2)\delta<\delta,~~~~\forall 1 \leq s\leq r.
$$
Recall that $F^n\circ\sigma\circ\theta\circ\eta\circ\nu=\delta\cdot(g\circ\eta\circ\nu)$.
By Lemma~\ref{lem:one-step-reparametrization}{\rm (1)} and {\rm (3)}, we have $\|g\circ\eta\circ\nu\|_\infty\leq3/2$ and
$$
\|D^s(g\circ\eta\circ\nu)\|_\infty
\leq N^{-s}\|D^s(g\circ\eta)\|_\infty\leq1,~~~~\forall 1 \leq s\leq r.
$$
Consequently, $\|F^n\circ\sigma\circ\theta\circ\eta\circ\nu\|_\infty\leq3\delta/2$ and $\|D^s(F^n\circ\sigma\circ\theta\circ\eta\circ\nu)\|_\infty\leq\delta$ for every $1\leq s\leq r$.
This establishes {\rm (3)}.

Finally, to verify {\rm (4)}, recall that $\|D^r g\|_\infty\leq2\max\big\{1,\|DF_{n-1}(0)\|\big\}$.
By Lemma~\ref{lem:one-step-reparametrization}{\rm (2)} and the inductive hypothesis~{\rm (4)}, we obtain
\begin{align*}
	\#\Theta_n
	&\leq\sum_{\theta\in\Theta_{n-1}}(\#\mathcal V_\theta)\cdot (\#\mathcal B) \leq(\#\Theta_{n-1})2^{m/r}C_1(m,r)N(r)^m \max\big\{1,~\|DF_{n-1}(0)\|^{m/r}\big\}\\
	&\leq C(m,r)^n\prod_{i=0}^{n-1}
	\max\big\{1,~\|DF_i(0)\|^{m/r}\big\}.
\end{align*}
This completes the induction and hence the proof.
\end{proof}

\subsection{Preliminaries for the zero counting theorem}\label{subsec:zero-counting-preliminaries}

We now derive a corollary of the local reparametrization Lemma~\ref{lem:bowen-ball-reparametrization} from the previous subsection, whose conclusions provide precisely the hypotheses needed for the zero-counting theorem in the next section.

Fix an integer $n\geq1$ and suppose that the assumptions of Lemma~\ref{lem:bowen-ball-reparametrization} are satisfied.
Assume further that $E_0=E_n$.
Define $G_n:=F^n-\id|_{E_0}$ wherever $F^n$ is defined.

\begin{Corollary}\label{cor:return-displacement-estimates}
Under the above assumptions, let $\Theta$ be the finite family of analytic reparametrizations given by Lemma~\ref{lem:bowen-ball-reparametrization}.
Then, $G_n$ is of class $C^r$ on an open neighborhood $U$ of $\bigcup_{\theta\in\Theta}(\sigma\circ\theta)([0,1]^m)$, and for every $\theta\in\Theta$, the map $\psi:=\sigma\circ\theta:(0,1)^m\to E_0$ satisfies the following properties:
\begin{enumerate}
	\item[(1)] $\psi$ is a $C^r$ map extending continuously to $[0,1]^m$;
	
	\item[(2)] $G_n\circ\psi$ is of class $C^r$ on $(0,1)^m$ and $\|G_n\circ\psi\|_{C^r}\leq 3\delta<1$;
	
	\item[(3)] $\|DG_n(z)\|\leq 2\Upsilon^n$ for every $z\in\psi([0,1]^m)$, and 
	           $$\|G_n(y)-G_n(x)-DG_n(x)(y-x)\|\leq (2\Upsilon)^{2n}\|y-x\|^2,~~~~\forall x,y\in\psi([0,1]^m).$$
\end{enumerate}
\end{Corollary}

\begin{proof}
As in Lemma~\ref{lem:bowen-ball-reparametrization}, we identify each $(E_k,\|\cdot\|_k)$ with $(\R^m,\|\cdot\|)$.
Set $K:=\bigcup_{\theta\in\Theta}(\sigma\circ\theta)([0,1]^m)$, which is compact.
By Lemma~\ref{lem:bowen-ball-reparametrization}{\rm (3)}, we have $\|F^j(x)\|\leq3\delta/2<2$ for every $x\in K$ and every $0\leq j\leq n-1$.
By continuity, there exists an open neighborhood $U$ of $K$ on which $\|F^j(x)\|<2$ for every $0\leq j\leq n-1$.
Consequently, both $F^n$ and $G_n=F^n-\id$ are well defined and of class $C^r$ on $U$.

Fix $\theta\in\Theta$ and set $\psi:=\sigma\circ\theta$.
Then {\rm (1)} follows immediately from the regularity of $\sigma$ and $\theta$ and the fact that $\theta$ extends continuously to $[0,1]^m$.

For {\rm (2)}, taking $j=0$ and $j=n$ in Lemma~\ref{lem:bowen-ball-reparametrization}{\rm (3)}, we have $\|\psi\|_{C^r}\leq 3\delta/2$ and $\|F^n\circ\psi\|_{C^r}\leq 3\delta/2$.
Since $G_n=F^n-\id$, it follows that $\|G_n\circ\psi\|_{C^r}\leq \|F^n\circ\psi\|_{C^r}+\|\psi\|_{C^r}\leq 3\delta<1$.

To verify {\rm (3)}, first note that, since $\|\mathcal F\|_{C^r}\leq\Upsilon$, it follows that $\|DF^n(x)\|\leq\Upsilon^n$ and hence $\|DG_n(x)\|\leq\Upsilon^n+1\leq2\Upsilon^n$ for every $x\in U$.
Now fix $x,y\in\psi([0,1]^m)$.
For every $0\leq j<n$, both $F^j(x)$ and $F^j(y)$ belong to the convex ball $\{v\in\R^m:\|v\|<2\}$.
Since $\|DF_j\|_\infty\leq\Upsilon$, the mean value inequality gives
$$
\|F^{j+1}(x)-F^{j+1}(y)\|
\leq\Upsilon\|F^j(x)-F^j(y)\|.
$$
Iterating this inequality, we obtain $\|F^j(x)-F^j(y)\|\leq\Upsilon^j\|x-y\|$ for every $0\leq j \leq n$.
By Taylor's theorem and the preceding estimate, we have
$$
\|F^{j+1}(y)-F^{j+1}(x)-DF_j(F^j(x))(F^j(y)-F^j(x))\|
\leq 2^{-1}\Upsilon\|F^j(y)-F^j(x)\|^2\leq2^{-1}\Upsilon^{2j+1}\|y-x\|^2
$$
for every $0\leq j<n$.
For convenience, set $R_j:=F^j(y)-F^j(x)-DF^j(x)(y-x)$ for $0\leq j\leq n$, so that $R_0=0$.
By the chain rule, we have
$$R_{j+1}-DF_j(F^j(x))R_j=F^{j+1}(y)-F^{j+1}(x)-DF_j(F^j(x))(F^j(y)-F^j(x)).$$
Consequently, for every $0\leq j<n$, we have $\|R_{j+1}\|\leq\Upsilon\|R_j\|+2^{-1}\Upsilon^{2j+1}\|y-x\|^2$.
Iterating this inequality and recalling that $R_0=0$, we obtain
$$
    \|R_n\|\leq2^{-1}\sum_{j=0}^{n-1}\Upsilon^{n+j}\|y-x\|^2\leq2^{-1} n \cdot \Upsilon^{2n-1}\|y-x\|^2
    \leq(2\Upsilon)^{2n}\|y-x\|^2.
$$
Since $G_n=F^n-\id$, we have $G_n(y)-G_n(x)-DG_n(x)(y-x)=R_n$.
This completes the proof.
\end{proof}

\section{Zero-counting theorem}\label{sec:zero-counting}
In this section, we establish a quantitative upper bound on the number of zeros of a smooth map at which the absolute value of the Jacobian determinant is uniformly bounded away from zero.

\begin{Theorem}\label{thm:zero-counting}
	For every pair of integers $m\geq1$ and $r\geq2$, there exists a positive constant $C_{m,r}$ with the following property.
	For any $L_1,L_2>0$ and $\eta>0$, let $\psi:(0,1)^m\to\R^m$ be a $C^r$ map admitting a continuous extension to $[0,1]^m$, and let $F:U\to\R^m$ be a $C^r$ map defined on an open neighborhood $U$ of $\psi([0,1]^m)$.
	Assume that
\begin{enumerate}
	\item [$\circ$] $\|DF(x)\|\leq L_1$ for every $x\in \psi([0,1]^m)$ and  $\|D^r(F\circ\psi)\|_\infty\leq 1$;
	\item [$\circ$] $\|F(y)-F(x)-DF(x)(y-x)\|\leq L_2\|y-x\|^2$ for every $x,y\in\psi([0,1]^m)$.
\end{enumerate}
Then, we have
\begin{equation}\label{eq:zero-count-bound}
\#\big\{x\in\psi([0,1]^m):F(x)=0,\ |\det DF(x)|\geq\eta\big\} 
\leq  
C_{m,r}\max\big\{1,\,\eta^{-2} L_1^{2m-2}L_2\big\}^{\frac{m}{r}}.
\end{equation}
\end{Theorem}

The idea of the proof of Theorem~\ref{thm:zero-counting} is to apply the one-step reparametrization lemma (Lemma~\ref{lem:one-step-reparametrization}) to a suitable rescaling of $F\circ\psi$.
This allows us to cover all zeros of $F$ in $\psi([0,1]^m)$ by finitely many compact connected sets on which $\|F\|$ is uniformly small.
We then show that each of these sets contains at most one zero $x$ of $F$ satisfying $|\det DF(x)|\geq\eta$.
For this purpose, we first establish the following uniqueness lemma.

\begin{Lemma}\label{lem:zero-uniqueness-on-connected-sets}
	Let $L_1,L_2>0$, and $\eta>0$.
	Let $U\subset \R^m$ be an open set, let $S\subset U$ be a connected subset, and let $F:U\to\R^m$ be a $C^1$ map satisfying
	\begin{enumerate}
	\item[(1)] $\|DF(x)\|\leq L_1$ and $\|F(x)\|\leq \eta^2/(8L_1^{2m-2}L_2)$ for every $x\in S$,
	\item[(2)] $\|F(y)-F(x)-DF(x)(y-x)\|\leq L_2\|y-x\|^2$ for every $x,y\in S$.
	\end{enumerate}
	Then $S$ contains at most one point $x$ satisfying $F(x)=0$ and $|\det DF(x)|\geq\eta$.
\end{Lemma}
\begin{proof}
	Assume that there exists $x\in S$ with $F(x)=0$ and $|\det DF(x)|\geq\eta$.
	Then $DF(x)$ is invertible, and we denote its singular values by $s_1\geq\cdots\geq s_m>0$.
	Since $s_1=\|DF(x)\|\leq L_1$, we have
	$$
	\eta\leq|\det DF(x)|=\prod_{i=1}^m s_i\leq L_1^{m-1}s_m,
	$$
	which implies that $s_m\geq\eta/L_1^{m-1}$.
	Consequently,
	\begin{equation}\label{eq:derivative-lower-bound}
		\|DF(x)v\|\geq\frac{\eta}{L_1^{m-1}}\|v\|, \quad\forall v\in\R^m.
	\end{equation}
	Combining this estimate with $F(x)=0$ and the assumption (2), for every $y\in S$ we have
	\begin{equation}\label{eq:quadratic-lower-bound}
		\|F(y)\|\geq\frac{\eta}{L_1^{m-1}}\|x-y\|-L_2\|x-y\|^2.
	\end{equation}

	Suppose for contradiction that there exists another point $y\in S$ with $y\neq x$ and $F(y)=0$.
	Then, by \eqref{eq:quadratic-lower-bound} we have
	$$
	\|x-y\|\geq\frac{\eta}{L_1^{m-1}L_2}=2\rho_\ast,
	~~\text{where}~~
	\rho_\ast:=\frac{\eta}{2L_1^{m-1}L_2}.
	$$
	Since $S$ is connected and the map $z\mapsto\|x-z\|$ is continuous on $S$, its image is an interval containing both $0$ and $\|x-y\|\geq2\rho_\ast$.
	Thus, there exists $z\in S$ such that $\|x-z\|=\rho_\ast$.
	Applying \eqref{eq:quadratic-lower-bound} to $z$, we obtain
	$$
	\|F(z)\|
	\geq\frac{\eta}{L_1^{m-1}}\rho_\ast
	-L_2\rho_\ast^2
	=\frac{\eta^2}{4L_1^{2m-2}L_2},
	$$
	which contradicts the assumption.
	This completes the proof.
\end{proof}

We are now ready to prove Theorem~\ref{thm:zero-counting}.
\begin{proof}[Proof of Theorem \ref{thm:zero-counting}]
	For convenience, we set $\varepsilon:=\eta^2/(16L_1^{2m-2}L_2)$.
	By the assumptions on $F$ and $\psi$, the map $\varepsilon^{-1}(F\circ\psi)$ is of class $C^r$ on $(0,1)^m$, extends continuously to $[0,1]^m$, and satisfies
	$$
	\|D^r(\varepsilon^{-1}(F\circ\psi))\|_\infty
	=\varepsilon^{-1}\|D^r(F\circ\psi)\|_\infty
	\leq\varepsilon^{-1}.
	$$
	Applying Lemma~\ref{lem:one-step-reparametrization} to $\varepsilon^{-1}(F\circ\psi)$, we obtain a finite family $\Phi$ of analytic reparametrizations $\varphi:(0,1)^m\to(0,1)^m$ extending continuously to $[0,1]^m$, such that
	\begin{enumerate}
		\item[(1)]
		$\big\{t\in[0,1]^m:\|(F\circ\psi)(t)\|\leq\varepsilon\big\}\subset\bigcup_{\varphi\in\Phi}\varphi([0,1]^m) \subset \big\{t\in[0,1]^m:\|(F\circ\psi)(t)\|\leq3\varepsilon/2\big\};$
		\item[(2)] $\#\Phi\leq C_1(m,r)\max\{1,\varepsilon^{-1}\}^{m/r}$.
	\end{enumerate}	
	For each $\varphi\in\Phi$, set $S_\varphi:=(\psi\circ\varphi)([0,1]^m)$.
	By continuity, each $S_\varphi$ is a compact connected subset of $\psi([0,1]^m)$.
	Moreover, by property~{\rm (1)}, we have $\{x\in\psi([0,1]^m):F(x)=0\}\subset\bigcup_{\varphi\in\Phi}S_\varphi,$
	and, for every $\varphi\in\Phi$,
	$$
	\sup_{x\in S_\varphi}\|F(x)\|
	\leq\frac{3\varepsilon}{2}
	=\frac{3\eta^2}{32L_1^{2m-2}L_2}
	<\frac{\eta^2}{8L_1^{2m-2}L_2}.
	$$
	By Lemma~\ref{lem:zero-uniqueness-on-connected-sets}, each $S_\varphi$ contains at most one zero $x$ of $F$ satisfying $|\det DF(x)|\geq\eta$.
	Consequently, by property~{\rm (2)},
	\begin{align*}
		\#\bigl\{x\in\psi([0,1]^m):F(x)=0,\ |\det DF(x)|\geq\eta\bigr\}
		&\leq\#\Phi\leq C_1(m,r)\max\{1,\varepsilon^{-1}\}^{m/r}\\
		&\leq C_{m,r}\max\bigl\{1,\eta^{-2}L_1^{2m-2}L_2\bigr\}^{m/r},
	\end{align*}
	where $C_{m,r}:=16^{m/r}C_1(m,r)$ depends only on $m$ and $r$.
	This completes the proof of Theorem~\ref{thm:zero-counting}.
\end{proof}

\section{Proof of Theorem~\ref{thm:finite-regularity-growth-bound}}\label{sec:periodic-point-counting}

Throughout this section, let $M$ be a compact $m$-dimensional smooth Riemannian manifold, let $d$ denote the Riemannian distance on $M$, and let $f:M\to M$ be a $C^r$ map with $r\geq2$.

\subsection{Counting hyperbolic periodic points in Bowen balls}\label{subsec:counting-in-bowen-balls}

For each $z\in M$, $n\geq1$, and $\rho>0$, define the Bowen ball of length $n$ and radius $\rho$ centered at $z$ by
$$
B_n(z,\rho):=\{x\in M:d(f^j(x),f^j(z))<\rho,\ \forall\,0\leq j\leq n\}.
$$
For each $\chi>0$ and $n\geq1$, set
$$
\mathcal P_n^\chi(f):=\{x\in\Per_n^\chi(f):f^n(x)=x\}.
$$
The key step in the proof of Theorem~\ref{thm:finite-regularity-growth-bound} is to establish an upper bound on the number of points in $\mathcal P_n^\chi(f)$ contained in a single Bowen ball.
The following result is obtained by combining Lemma~\ref{lem:bowen-ball-reparametrization}, Corollary~\ref{cor:return-displacement-estimates}, and Theorem~\ref{thm:zero-counting}.
Recall the definition of $R(f)$ given in \eqref{eq:derivative-growth-rate}.

\begin{Proposition}\label{prop:bowen-ball-count}
Let $M$ be a compact $m$-dimensional smooth Riemannian manifold and let $f:M\to M$ be a $C^r$ map with $r\geq2$.
For every $\chi>0$ and $\varepsilon>0$, there exist constants $\rho=\rho(f,r,\varepsilon)>0$ and $A=A(f,r,\chi,\varepsilon)\geq1$ such that
$$
\#\bigl(\mathcal P_n^\chi(f)\cap B_n(z,\rho)\bigr)
\leq A\exp\Big[n \Big(\frac{m(2m+1)R(f)}{r}+\varepsilon\Big)\Big]$$
for every integer $n\geq1$ and every $z\in M$.
\end{Proposition}

\begin{proof}
Let $C(m,r)>1$ be given by Lemma~\ref{lem:bowen-ball-reparametrization}.
Fix $\varepsilon>0$ and set $\varepsilon_1:=r\varepsilon/[2m(2m+1)]$.
By the definition of $R(f)$, we can choose a sufficiently large integer $p=p(f,m,r,\varepsilon)$ such that
\begin{equation}\label{eq:block-length}
	\frac{1}{p}\left(\log C(m,r)+\frac{4m(2m+1)}{r}\right)\leq \frac{\varepsilon}{2},~~~~\|Df^i\|_{\infty}\leq \exp \Big(p\big(R(f)+\varepsilon_1\big)\Big),~~\forall 1\leq i\leq p.
\end{equation}
In order to apply the results established in the previous sections, we first choose a uniform injectivity radius of $M$.
Since $M$ is compact, one can choose $r_{\mathrm{inj}}>0$ such that for every $x\in M$:
\begin{enumerate}
	\item[$\bullet$] $\exp_x: \{v\in T_xM: \|v\|\leq 2r_{\mathrm{inj}} \} \rightarrow M$ is a $C^{\infty}$ embedding;
	\item[$\bullet$] $\|D_{v}(\exp_x)\|\leq \sqrt{2}$ for all $\|v\|\leq 2r_{\mathrm{inj}}$, and $\|D_y(\exp_x^{-1})\|\leq \sqrt{2}$ for all $y\in B(x,r_{\mathrm{inj}})$.
\end{enumerate}
Set $r_p:=\bigl(4\max\{1,~\|Df\|_{\infty}\}\bigr)^{-p}\cdot r_{\mathrm{inj}}$.
Then, for every $x\in M$ and every $1\leq i \leq p$, the local lift
$$\hat{f}^i_{x}:=\exp_{f^i(x)}^{-1} \circ f^i \circ \exp_{x}:\{v\in T_xM: \|v\|\leq r_p\} \rightarrow T_{f^i(x)}M$$
is well defined, and by compactness there exists a constant $K_p:=K(f,r,p)\geq 1$ such that 
$$\|\hat{f}^i_{x}\|_{C^r}\leq K_p, \quad \forall\, x\in M,~~ \forall\, 1\leq i\leq p.$$
Define the rescaled local lifts $\widetilde{f}_x^i$ by
$$\widetilde{f}_x^{i}(v):=\kappa^{-1} \cdot \hat{f}^i_{x}(\kappa v),~~~ v\in T_xM,~~\|v\|\leq 2,~~\text{where}~~\kappa:=\min \left\{ \frac{r_p}{2},\, K_p^{-1},\, 1\right\}.$$
Then, for every $1\leq i\leq p$, every $x\in M$, and every $v\in T_xM$ with $\|v\|\leq 2$, we have 
\begin{enumerate}
	\item[(1)] $\widetilde{f}_x^i(0)=0$, $\|D\widetilde{f}_x^i(0)\|=\|Df^i(x)\|\leq \|Df^{i}\|_{\infty}$, and $\|D\widetilde{f}_x^i(v)\|\leq 2\|Df^{i}\|_{\infty}\leq 2e^{p(R(f)+\varepsilon_1)}$;
	\item[(2)] $\|D^s\widetilde{f}_x^i(v)\|=\kappa^{s-1} \|D^s\hat{f}^i_{x}(\kappa v)\|\leq 1$ for every $2\leq s \leq r$;
	\item[(3)] $\|\widetilde{f}_x^i(v)\|\leq 4\|Df^i\|_{\infty}$, and hence $\|\widetilde{f}_x^i\|_{C^r} \leq 4\max\{1,~\|Df^i\|_{\infty}\}\leq 4e^{p(R(f)+\varepsilon_1)}$.
\end{enumerate}
Set $\Upsilon:=4e^{p(R(f)+\varepsilon_1)}$, and let $\delta:=\delta_0(r,\Upsilon)>0$ be the constant given by Lemma~\ref{lem:bowen-ball-reparametrization}.
We now choose the radius $\rho$ in the proposition to be
$$\rho:=\frac{\kappa\delta}{4\sqrt{m}}.$$
Note that $\rho>0$ depends only on $m$, $r$, $\varepsilon$, and $(M,f)$.

Now fix an integer $n\geq1$ and a point $z\in M$.
If $\mathcal P_n^\chi(f)\cap B_n(z,\rho)=\emptyset$, the conclusion is immediate.
Thus, we may assume that there exists a point $x_0\in\mathcal P_n^\chi(f)\cap B_n(z,\rho)$.
Write $n=(k-1)p+q$ with integers $k\geq1$ and $1\leq q\leq p$.
We define the sequences $\mathcal E=\{E_i\}_{i=0}^k$ and $\mathcal F=\{F_i\}_{i=0}^{k-1}$ as follows:
\begin{enumerate}
\item[(1)] $(E_i,\|\cdot\|_i):=(T_{f^{ip}(x_0)}M,\|\cdot\|)$ for every $0\leq i<k$, and $E_k:=T_{f^n(x_0)}M=E_0$;
\item[(2)] $F_i:=\widetilde{f}_{f^{ip}(x_0)}^p$ for every $0\leq i<k-1$, and $F_{k-1}:=\widetilde{f}_{f^{(k-1)p}(x_0)}^q$.
\end{enumerate}
By construction, each $F_i$ is well defined on $\{v\in E_i:\|v\|_i<2\}$, and $\|\mathcal F\|_{C^r}\leq\Upsilon$.
In particular, the sequences $\mathcal E$ and $\mathcal F$ satisfy the assumptions of Lemma~\ref{lem:bowen-ball-reparametrization}.

Recall the lifted Bowen ball $B_k(\delta,\mathcal{F})$ defined in \eqref{eq:lifted-bowen-ball}.
For each $y\in B_n(z,\rho)$, set $v_y:=\kappa^{-1}\exp_{x_0}^{-1}(y)$.
By the construction of the maps $F_i$ and the fact that both $x_0$ and $y$ belong to $B_n(z,\rho)$, we obtain
$$
	\max_{0\leq j\leq k}\|F^j(v_y)\|_j
	\leq\kappa^{-1}\max_{0\leq i\leq n}d(f^i(x_0),f^i(y))
	<\frac{2\rho}{\kappa}
	=\frac{\delta}{2\sqrt{m}}.
$$
Consequently, $v_y\in B_k\big(\delta/(2\sqrt{m}),\mathcal F\big)$.
It follows that
\begin{equation}\label{eq:lifted-periodic-points}
	\begin{aligned}
		\kappa^{-1}\exp_{x_0}^{-1}
		\bigl(\cP_n^\chi(f)\cap B_n(z,\rho)\bigr)
		&\subset
		\kappa^{-1}\exp_{x_0}^{-1}
		\bigl(\cP_n^\chi(f)\cap B(x_0,r_{\mathrm{inj}})\bigr)
		\cap B_k\left(\delta/(2\sqrt{m}),\mathcal F\right)\\
		&=:\cP_n(\cF,\chi).
	\end{aligned}
\end{equation}
Finally, set $G_k:=F^k-\id_{E_0}$ wherever $F^k$ is defined.

\begin{Claim}
	For every $\chi>0$, there exists $\eta_\chi>0$ such that, for every $v\in\cP_n(\cF,\chi)$, we have
	$$G_k(v)=0~~~\text{and}~~|\det DG_k(v)|\geq\eta_\chi.$$
\end{Claim}

\begin{proof}[Proof of the Claim]
	Fix $v\in\cP_n(\cF,\chi)$ and set $x:=\exp_{x_0}(\kappa v)\in\cP_n^\chi(f)\cap B(x_0,r_{\mathrm{inj}})$.
	By the construction of $\cF$, we have
	$$
	F^k(u)=\kappa^{-1}\bigl(\exp_{x_0}^{-1}\circ f^n\circ\exp_{x_0}\bigr)(\kappa u)
	$$
	for every $u$ in a neighborhood of $v$.
	Since $f^n(x)=x$, it follows that $F^k(v)=v$, and hence $G_k(v)=0$.
	Moreover, differentiating the above identity at $v$, we see that $DF^k(v)$ and $Df^n(x)$ are conjugate. Thus,
	$$
	\det DG_k(v)=\det\bigl(Df^n(x)-\id_{T_xM}\bigr).
	$$
	Let $\mu_1,\ldots,\mu_m\in\CC$ be the eigenvalues of $Df^n(x)$, counted with multiplicity.
	Since $x\in\cP_n^\chi(f)$, every eigenvalue $\mu_i$ satisfies either $|\mu_i|<e^{-\chi n}$ or $|\mu_i|>e^{\chi n}$.
	By the reverse triangle inequality,
	\begin{equation}\label{eq:determinant-gap}
		|\det DG_k(v)|
		=\prod_{i=1}^m|\mu_i-1|
		\geq(1-e^{-\chi n})^m
		\geq(1-e^{-\chi})^m
		=:\eta_\chi>0.
	\end{equation}
	This proves the claim.
\end{proof}

By choosing a linear isometry, we identify $(E_0,\|\cdot\|_0)$ with $(\R^m,\|\cdot\|)$.
Consider the affine map $\sigma:[0,1]^m\to E_0$ defined by
$$
\sigma(w):=\frac{\delta}{\sqrt{m}}(w-w_0),
\qquad w_0:=(1/2,\ldots,1/2).
$$
By construction, $\sigma([0,1]^m)$ is a closed cube centered at the origin satisfying
$$
\big\{v\in E_0:\|v\|_0\leq\delta/(2\sqrt{m}) \big\}
\subset\sigma([0,1]^m)
\subset \big\{v\in E_0:\|v\|_0\leq\delta/2 \big\}.
$$
Moreover, since $\sigma$ is affine, we have $\|\sigma\|_{C^r}\leq\delta$.
It follows from \eqref{eq:lifted-periodic-points} that
$$
\cP_n(\cF,\chi)\subset\sigma([0,1]^m)\cap B_k(\delta,\cF).
$$
Set $L_{1,k}:=2\Upsilon^k=2\bigl(4e^{p(R(f)+\varepsilon_1)}\bigr)^k$ and $L_{2,k}:=(2\Upsilon)^{2k}$.
By Lemma~\ref{lem:bowen-ball-reparametrization} and Corollary~\ref{cor:return-displacement-estimates}, there exist a finite family $\Theta$ of analytic reparametrizations $\theta:(0,1)^m\to(0,1)^m$ extending continuously to $[0,1]^m$, and an open neighborhood $U$ of $\bigcup_{\theta\in\Theta}(\sigma\circ\theta)([0,1]^m)$ on which $G_k$ is of class $C^r$.
For each $\theta\in\Theta$, set $\psi_\theta:=\sigma\circ\theta$, which is a $C^r$ map extending continuously to $[0,1]^m$.
The following properties hold:
\begin{enumerate}
	\item[(1)] $\cP_n(\cF,\chi)\subset\bigcup_{\theta\in\Theta}\psi_\theta([0,1]^m)$;
	
	\item[(2)] $\#\Theta\leq C(m,r)^k\prod_{i=0}^{k-1}\max\{1,\|DF_i(0)\|\}^{m/r}\leq C(m,r)^k e^{(m/r)\cdot pk(R(f)+\varepsilon_1)}$;
	
	\item[(3)] $\|D^r(G_k\circ\psi_\theta)\|_\infty\leq\|G_k\circ\psi_\theta\|_{C^r}<1$ for every $\theta\in \Theta$;
	
	\item[(4)] $\|DG_k(x)\|\leq L_{1,k}$ and $\|G_k(y)-G_k(x)-DG_k(x)(y-x)\|\leq L_{2,k}\|y-x\|^2$ for every $\theta\in\Theta$ and every $x,y\in\psi_\theta([0,1]^m)$.
\end{enumerate}
By \eqref{eq:lifted-periodic-points}, the claim, and property~{\rm (1)}, we obtain
\begin{align*}
	\#\bigl(\cP_n^\chi(f)\cap B_n(z,\rho)\bigr)
	&\leq \#\cP_n(\cF,\chi)\\
	&\leq \sum_{\theta\in\Theta}
	\#\bigl\{v\in\psi_\theta([0,1]^m):
	G_k(v)=0,\ |\det DG_k(v)|\geq\eta_\chi\bigr\}.
\end{align*}
For every $\theta\in\Theta$, properties~{\rm (3)--(4)} ensure that $G_k$ and $\psi_\theta$ satisfy the hypotheses of Theorem~\ref{thm:zero-counting} with $L_1=L_{1,k}$, $L_2=L_{2,k}$, and $\eta=\eta_\chi$.
Applying Theorem~\ref{thm:zero-counting} and using property~{\rm (2)}, we obtain
\begin{align*}
	\#\bigl(\cP_n^\chi(f)\cap B_n(z,\rho)\bigr)
	&\leq \sum_{\theta\in\Theta} C_{m,r} \left(\eta_\chi^{-2}L_{1,k}^{2m-2}L_{2,k}\right)^{\frac{m}{r}}\\
	&\leq C_{m,r}C(m,r)^{k} e^{\frac{mpk(R(f)+\varepsilon_1)}{r}} \left(\eta_\chi^{-2}L_{1,k}^{2m-2}L_{2,k}\right)^{\frac{m}{r}}.
\end{align*}
Recall that $n=(k-1)p+q$ with $1\leq q\leq p$.
Thus, $k\leq n/p+1$ and $kp\leq n+p$.
Hence,
\begin{align*}
	L_{1,k}^{2m-2}L_{2,k}
	&= 2^{2m-2}\cdot 4^{(2m-2)k}\cdot 8^{2k}\cdot e^{2mpk(R(f)+\varepsilon_1)}\\
	&\leq \bigl(2^{2m-2}\cdot 4^{2m+1} e^{2mp(R(f)+\varepsilon_1)}\bigr)
	\cdot 4^{\frac{(2m+1)n}{p}} e^{2mn(R(f)+\varepsilon_1)}.
\end{align*}
Combining these estimates with the preceding inequality, we obtain
\begin{align*}
	\#\bigl(\cP_n^\chi(f)\cap B_n(z,\rho)\bigr)
	&\leq A\,C(m,r)^{\frac{n}{p}}
	4^{\frac{nm(2m+1)}{pr}}
	\exp\left[\frac{m(2m+1)(R(f)+\varepsilon_1)}{r}\,n\right]\\
	&= A\exp\left[
	\left(
	\frac{\log C(m,r)}{p}
	+\frac{m(2m+1)\log 4}{pr}
	+\frac{m(2m+1)(R(f)+\varepsilon_1)}{r}
	\right)n
	\right],
\end{align*}
where $A=A(f,r,\chi,\varepsilon)\geq1$ is independent of $n$ and $z$.
By \eqref{eq:block-length} and our choice of $\varepsilon_1$, we conclude that
$$
\#\bigl(\cP_n^\chi(f)\cap B_n(z,\rho)\bigr)
\leq A\exp\left[\left(\frac{m(2m+1)R(f)}{r}+\varepsilon\right)n\right].
$$
This completes the proof.
\end{proof}

\subsection{Proof of Theorem~\ref{thm:finite-regularity-growth-bound}}\label{subsec:global-count}

Having established Proposition~\ref{prop:bowen-ball-count}, we now prove Theorem~\ref{thm:finite-regularity-growth-bound} by a standard covering argument using minimal spanning sets.

\begin{proof}[Proof of Theorem~\ref{thm:finite-regularity-growth-bound}]
Fix $\chi>0$ and $\varepsilon>0$, and let $\rho=\rho(f,r,\varepsilon)>0$ and $A=A(f,r,\chi,\varepsilon)\geq1$ be the constants given by Proposition~\ref{prop:bowen-ball-count}.
For each $N\geq1$, choose an $(N+1,\rho/2)$-spanning set $\mathcal S_N\subset M$ of minimal cardinality.
Then $M=\bigcup_{z\in\mathcal S_N}B_N(z,\rho)$.
By the definition of topological entropy, there exists a constant $C_{\rho,\varepsilon}\geq1$ such that for every $N\geq1$
$$
\#\mathcal S_N\leq C_{\rho,\varepsilon}
\exp\bigl((\htop(f)+\varepsilon)N\bigr).
$$
Since $\Per_N^\chi(f)=\bigcup_{n=1}^N\mathcal P_n^\chi(f)$ and $B_N(z,\rho)\subset B_n(z,\rho)$ whenever $1\leq n\leq N$, we have
$$
\Per_N^\chi(f)
=\bigcup_{n=1}^N\bigcup_{z\in\mathcal S_N}
\bigl(\mathcal P_n^\chi(f)\cap B_n(z,\rho)\bigr).
$$
Applying Proposition~\ref{prop:bowen-ball-count}, we obtain
\begin{align*}
	\#\Per_N^\chi(f)
	&\leq\sum_{n=1}^N\sum_{z\in\mathcal S_N}
	\#\bigl(\mathcal P_n^\chi(f)\cap B_n(z,\rho)\bigr)\\
	&\leq A \cdot (\#\mathcal S_N) \cdot
	\sum_{n=1}^N
	\exp\left[\left(\frac{m(2m+1)R(f)}{r}+\varepsilon\right)n\right]\\
	&\leq C_{\rho,\varepsilon}AN
	\exp\left[\left(\htop(f)+\frac{m(2m+1)R(f)}{r}
	+2\varepsilon\right)N\right].
\end{align*}
In particular, $\Per_N^\chi(f)$ is finite for every $N\geq1$.
Since $\varepsilon>0$ is arbitrary, it follows that
$$
\limsup_{N\to\infty}\frac{1}{N}
\log^{+} \#\Per_N^\chi(f)
\leq\htop(f)+\frac{m(2m+1)R(f)}{r}.
$$
This completes the proof of Theorem~\ref{thm:finite-regularity-growth-bound}.
\end{proof}

\section{Periodic entropy expansiveness and its consequences}\label{sec:periodic-expansiveness}

In this section, we present several consequences of our main results.
Recall the definition of $\Per_n^\chi(f)$ in \eqref{eq:hyperbolic-periodic-points}.
Let $\Per^\chi(f)=\bigcup_{n\geq 1} \Per_n^\chi(f)$ be the set of all $\chi$-hyperbolic periodic points.

By the work of Newhouse and Buzzi~\cite{Newhouse1989,Buzzi1997}, every $C^\infty$ map of a compact manifold is asymptotically $h$-expansive in the sense of Misiurewicz~\cite{Misiurewicz1976}.
The following corollary provides a periodic analogue of this result.
We first show that $C^\infty$ maps in arbitrary dimensions satisfy the asymptotic periodic expansiveness property introduced by Burguet~\cite[Section~2]{Burguet} (answering \cite[Question~3.1]{Burguet} in arbitrary dimension).

\begin{Corollary}\label{cor:asymptotic-periodic-expansiveness}
	Let $M$ be a compact $m$-dimensional smooth Riemannian manifold and let $f:M\to M$ be a $C^\infty$ map.
	Then, for every $\chi>0$, the map $f$ is asymptotically $\Per^\chi(f)$-expansive, namely,
	\begin{equation}\label{eq:asymptotic-periodic-expansiveness}
		\lim_{\rho\to0}\limsup_{n\to\infty}\frac{1}{n}\log^+\,\sup_{z\in M}\#\bigl(\Per_n^\chi(f)\cap B_n(z,\rho)\bigr)=0.
	\end{equation}
\end{Corollary}
This corollary follows directly from Proposition~\ref{prop:bowen-ball-count} and the discussion in the proof of Theorem~\ref{thm:finite-regularity-growth-bound}.
In fact, for every integer $r\geq2$ and every $C^r$ map $f$, we have
\begin{equation}\label{eq:local-periodic-growth-bound}
	\lim_{\rho\to 0}\limsup_{n\to\infty}\frac{1}{n}\log^+\sup_{z\in M}\#\bigl(\Per_n^\chi(f)\cap B_n(z,\rho)\bigr)
	\leq\frac{m(2m+1)R(f)}{r}.
\end{equation}
In the case where $f$ is of class $C^\infty$, the desired conclusion follows by letting $r\to\infty$.

\begin{Corollary}\label{cor:maximal-entropy-limits}
Under the assumptions of Corollary~\ref{cor:asymptotic-periodic-expansiveness}, suppose that there exists a sequence of integers $n_k\to\infty$ such that $\Per_{n_k}^\chi(f)\neq\emptyset$ for every $k\geq1$ and
$$
\lim_{k\to\infty}\frac{1}{n_k}\log\#\Per_{n_k}^\chi(f)=\htop(f).
$$
Then every weak-$*$ accumulation point of the sequence of probability measures
$$
\mu_k:=\frac{1}{\#\Per_{n_k}^\chi(f)}
\sum_{z\in\Per_{n_k}^\chi(f)}\delta_z
$$
is a measure of maximal entropy for $f$.
\end{Corollary}
Note that, even if $f$ is not invertible, for every periodic point $z$ of least period $p$, the differentials $Df^p(z)$ and $Df^p(f(z))$ have the same characteristic polynomial, by the identity $\det(t\id-AB)=\det(t\id-BA)$.
In particular, all points on the same periodic orbit have the same Lyapunov exponents, counted with multiplicity.
Consequently, $f$ restricts to a bijection of $\Per_{n_k}^\chi(f)$ onto itself, and hence each $\mu_k$ is an $f$-invariant probability measure.
Corollary~\ref{cor:maximal-entropy-limits} then follows from Corollary~\ref{cor:asymptotic-periodic-expansiveness} by the same argument as in \cite[Corollary~2.1]{Burguet}.
Theorem~\ref{thm:smooth-growth-bound} also admits a weighted version in terms of topological pressure.
\begin{Corollary}\label{cor:pressure-bound}
	Let $M$ be a compact $m$-dimensional smooth Riemannian manifold and let $f:M\to M$ be a $C^\infty$ map.
	Then, for every $\chi>0$ and every continuous function $\varphi:M\to\R$, we have
	\begin{equation}\label{eq:pressure-bound}
		\limsup_{n\to\infty}\frac{1}{n}\log\sum_{z\in\cP_n^\chi(f)}e^{S_n\varphi(z)}
		\leq P(f,\varphi),
	\end{equation}
	where $S_n\varphi(z):=\sum_{j=0}^{n-1}\varphi(f^j(z))$ and $P(f,\varphi)$ denotes the topological pressure of $f$ with respect to $\varphi$.
\end{Corollary}
\begin{proof}
	Fix $\rho>0$ and set $\omega_\varphi(\rho):=\sup_{d(x,y)\leq\rho}|\varphi(x)-\varphi(y)|$.
	By the uniform continuity of $f$, there exists $\delta\in(0,\rho)$ such that $d(f(x),f(y))<\rho$ whenever $d(x,y)\leq\delta$.
	Then, for every $w\in M$ and every $z\in B_n(w,\rho)$, we have
	$$
	S_n\varphi(z)\leq S_n\varphi(w)+n\omega_\varphi(\rho).
	$$
	For each $(n,\delta)$-spanning set $E$ of $f$, by $\cP_n^\chi(f)\subset\Per_n^\chi(f)$ we have
	\begin{align*}
		\sum_{z\in\cP_n^\chi(f)}e^{S_n\varphi(z)}
		&\leq\sum_{w\in E}\sum_{z\in\cP_n^\chi(f)\cap B_n(w,\rho)}
		e^{S_n\varphi(z)}\\
		&\leq\left(\sup_{w\in M}\#\bigl(\Per_n^\chi(f)\cap B_n(w,\rho)\bigr)\right)
		e^{n\omega_\varphi(\rho)}\sum_{w\in E}e^{S_n\varphi(w)}.
	\end{align*}
	Taking the infimum over all $(n,\delta)$-spanning sets $E$ of $f$, we obtain
	$$
	\sum_{z\in\cP_n^\chi(f)}e^{S_n\varphi(z)}
	\leq\left(\sup_{w\in M}\#\bigl(\Per_n^\chi(f)\cap B_n(w,\rho)\bigr)\right)
	e^{n\omega_\varphi(\rho)}Q_n(f,\varphi,\delta),
	$$
	where
	$$
	Q_n(f,\varphi,\delta):=
	\inf\big\{\sum_{w\in E}e^{S_n\varphi(w)}:
	E\text{ is an }(n,\delta)\text{-spanning set of }f\big\}.
	$$
	By the definition of topological pressure, we have
	$$
	\limsup_{n\to\infty}\frac{1}{n}\log Q_n(f,\varphi,\delta)
	\leq P(f,\varphi).
	$$
	It follows that
	\begin{align*}
		\limsup_{n\to\infty}\frac{1}{n}\log
		\sum_{z\in\cP_n^\chi(f)}e^{S_n\varphi(z)}
		\leq P(f,\varphi)+\omega_\varphi(\rho)
		+\limsup_{n\to\infty}\frac{1}{n}
		\log^+\sup_{w\in M}\#\bigl(\Per_n^\chi(f)\cap B_n(w,\rho)\bigr).
	\end{align*}
	Since $\varphi$ is continuous and $M$ is compact, we have $\omega_\varphi(\rho)\to0$ as $\rho\to 0$.
	Combining this with Corollary~\ref{cor:asymptotic-periodic-expansiveness} and letting $\rho\to 0$, we obtain \eqref{eq:pressure-bound}.
	This completes the proof.
\end{proof}

\subsection*{Acknowledgements}
The authors gratefully acknowledge the support of the Tianyuan Mathematical Center in Northeast China.

\subsection*{Data availibility statement}
No data availability statement is required, as no experimental data is involved.

\subsection*{Ethics declarations}
\noindent \textbf{Conflict of interest} \
The authors state that there is no conflict of interest.

\bigskip
\begingroup
\scriptsize
\setlength{\tabcolsep}{0pt}
\renewcommand{\arraystretch}{1.1}

\noindent
\begin{tabular*}{\linewidth}{@{\extracolsep{\fill}}lll@{}}
  {\footnotesize\bfseries Chiyi Luo} &
  {\footnotesize\bfseries Xiao Ma} &
  {\footnotesize\bfseries Dawei Yang} \\[2pt]
  School of Mathematics and Statistics &
  School of Mathematical Sciences &
  School of Mathematical Sciences \\
  Jiangxi Normal University &
  University of Science and Technology of China &
  Soochow University \\
  Nanchang 330022, P.R. China &
  Hefei 230026, P.R. China &
  Suzhou 215006, P.R. China \\[1pt]
  \texttt{luochiyi98@gmail.com} &
  \texttt{xiaoma@ustc.edu.cn} &
  \texttt{yangdw@suda.edu.cn}
\end{tabular*}\par
\endgroup
\end{document}